\documentclass[preprint,12pt]{elsarticle}

\usepackage{amsmath,amsthm,amscd,amssymb}
\usepackage{enumerate}
\usepackage{xcolor}
\usepackage{algorithm}
\usepackage{algpseudocode}

\newtheorem{theorem}{Theorem} 
\newtheorem{proposition}{Proposition}
\newtheorem{lemma}{Lemma}
\newtheorem{corollary}{Corollary}

\journal{Journal}

\begin{document}
	
	\begin{frontmatter}
		
		
		
		\title{Lie Metabelian Skew-Symmetric Elements in Group Algebras}
		
		\author{Zsolt Adam Balogh}
		\ead{baloghzsa@gmail.com}
		\fntext[label2]{\noindent 
			\\The research was supported by UAEU Research}
		\address{Department of Mathematical Sciences\\
			 United Arab Emirates University, Al Ain, \\
			 United Arab Emirates, P.O.Box: 15551}

\begin{abstract}
	We investigate the relationship between the Lie identities satisfied by the symmetric and skew-symmetric elements of group algebras endowed with the classical involution and those satisfied by the entire group algebra. We first establish a general theorem showing that, over a field of arbitrary characteristic, every multilinear Lie identity satisfied by either the symmetric or the skew-symmetric elements of a group algebra is inherited by the entire group algebra, provided that the center of the underlying group contains an element of infinite order.
	
	We then focus on the Lie-metabelian property of skew-symmetric elements. 
	Let $G$ be a group containing no elements of order $2$ and $FG$ its group algebra over a field $F$ of characteristic $p\ne 2$. We prove that the Lie algebra of skew-symmetric elements is Lie metabelian if and only if the entire group algebra is Lie metabelian. Furthermore, we provide a complete group-theoretical characterization of this property.
\end{abstract}
			
		
	\end{frontmatter}

\section{Introduction}

Let $FG$ be the group algebra of a group $G$ over a field $F$ of characteristic $p$. 
Since the group anti-automorphism that maps every element to its inverse extends linearly to the entire group algebra, \(FG\) is naturally an algebra with involution. This involution plays an important role in the study of the structural properties of the algebra and is called the classical involution. Research concerning the classical involution on group algebras has focused primarily on symmetric, skew-symmetric, and unitary elements.

The Lie properties of group algebras have been investigated by many authors, mainly because of their close relationship with the structure of the unit group. Laue \cite{Laue1984} and Du \cite{Du1992} proved that the nilpotency class of the unit group coincides with the Lie nilpotency index in a modular group algebra. Levin and Rosenberger \cite{LevinBochum1986} described the Lie metabelian group algebras. Shalev \cite{Shalev1991} established the group algebras of finite \(p\)-groups over fields of odd characteristic whose unit groups are metabelian. These results imply that, in odd characteristic, a group algebra is Lie metabelian if and only if its unit group is metabelian. In characteristic \(2\), however, these two properties are not equivalent. The corresponding characterizations in $2$ characteristic case were obtained by Coleman, Sandling, and Kurdics \cite{Coleman1998, Kurdics1996}. These results provided further motivation for studying Lie properties of group algebras, including Lie nilpotency, Lie derived length, and Lie \(n\)-Engel properties \cite{Balogh_Juhasz_India, Bhandari1992, Bovdi1999,Kurdics1996a, Kurdics1998,Sahai1995, Sahai2017, Sahai2020,  Sahai_2018,Shalev1991a, Shalev1992, Shalev1994}.

Levin and Rosenberger \cite{Levin1994} initiated the study of Lie-metabelian symmetric and skew-symmetric elements in group algebras. An element \(x\in FG\) is called symmetric with respect to the classical involution \(*\) if \(x^*=x\), and skew-symmetric if \(x^*=-x\). It is important to note that the set
\[
(FG)^-=\{x\in FG\mid x^*=-x\}
\]
of skew-symmetric elements is a Lie subalgebra of \(FG\), whereas the set
\[
(FG)^+=\{x\in FG\mid x^*=x\}
\]
of symmetric elements is not, in general, closed under the Lie bracket. The investigation of group algebras whose Lie subalgebra of skew-symmetric elements is Lie metabelian was continued by Lee, Sehgal, and Spinelli \cite{Lee2009, LEE2013}, nevertheless, a complete characterization has not yet been obtained. In particular, gaps remained in characteristic $2$ and $3$ and for infinite groups when the underlying field has odd characteristic and the group contains no elements of order \(2\). In characteristic \(2\), the symmetric and skew-symmetric elements coincide, and this case has also been studied by several authors. A summary of the results obtained in this area can be found in the book \cite{Lee2010}.

Our first main theorem establishes a general principle for extending multilinear Lie identities satisfied by the symmetric or skew-symmetric elements of a group algebra to the entire group algebra, provided that the center of the underlying group contains an element of infinite order.
We note that the result holds over fields of arbitrary characteristic, and applies equally to symmetric and skew-symmetric elements.
\begin{theorem}\label{lievanish}
	Let \(F\) be a field and let \(G\) be a group whose center contains an element of infinite order. If a multilinear polynomial
	\[
	f(x_1,\ldots,x_d)\in F\langle x_1,\ldots,x_d\rangle
	\]
	vanishes on \((FG)^-\), then it vanishes on \(FG\).
\end{theorem}

The second main result of this paper completes the characterization of Lie-metabelian skew-symmetric elements in group algebras endowed with the classical involution, under the assumption that the underlying group contains no elements of order two. Our main theorem is the following.

\begin{theorem}
	Let $G$ be a group containing no elements of order $2$ and $FG$ its group algebra over a field $F$ of characteristic $p\ne 2$.
	Then the following statements are equivalent
	\begin{enumerate}
		\item [1.] $FG\text{ is Lie metabelian}$,		
		\item [2.] $(FG)^-\text{ is Lie metabelian}$,
		\item [3.] $G\text{ is abelian}, \text{or } p=3,\,\, G'\cong C_3$ and $G'\le Z(G)$.
	\end{enumerate}
\end{theorem}

\section{Preliminaries}

Let $A$ be an associative algebra. Write \([x,y]=xy-yx\) for algebra commutators, and \((g,h)=g^{-1}h^{-1}gh\) for group commutators.
Every associative algebra becomes a Lie algebra under the Lie bracket defined above. We denote this associated Lie algebra by \(L\).
Consider the following multivariate polynomial
\begin{equation}\label{metabelequation}
	f(x_1,x_2,x_3,x_4) = [[x_1,x_2],[x_3,x_4]].
\end{equation}
The Lie metabelian property is equivalent to $L$ satisfying the polynomial identity:
\begin{equation*}
	f(x_1,x_2,x_3,x_4) = 0.
\end{equation*}

First, let us establish some standard notations. Let $\operatorname{dl}_L(L)$ denote the Lie derived length of $L$.
Let \(G\) be a group, and denote its center, commutator subgroup, and Frattini subgroup by \(Z(G)\), \(G'\), and \(\Phi(G)\), respectively. 
Let $\gamma_i(G)$ denote the $i$-th term of the lower central series of $G$. Let $*$ continue to denote the classical involution in the $FG$ algebra, and let $(FG)^-$ be the set of skew-symmetric elements with respect to this involution.

In the rest of this section, we prove several lemmas and corollaries that we will need for the proof of the main theorem.
The following proposition is a consequence of the main theorem of the paper by Balogh and Juhász \cite{Balogh_Juhasz_India}.

\begin{proposition}\label{balogh-juhasz}
	Let $G$ be a nilpotent $p$-abelian group with cyclic derived subgroup, where $p$ is an odd prime, and let $F$ be a field of characteristic $p$. Then
	\[
		\operatorname{dl}_L((FG)^-)
		=\operatorname{dl}_L(FG)
		=\left\lceil\log_2(|G'|+1)\right\rceil.
	\]
\end{proposition}

Let $FG$ be a group algebra of a $3$-group $G$ over a field of characteristic $3$. 
In this lemma we prove that if the skew-symmetric element of $FG$ is a Lie metabelian Lie subalgebra, then it forces that the derived subgroup of $G$ is a finite $3$-group to have order at most $3$.

\begin{lemma}\label{case_3}
	Let $G$ be a finite $3$-group, and let $F$ be a field of
	characteristic $3$. If $(FG)^-$ is Lie metabelian, then $|G'|\le 3$.
\end{lemma}

\begin{proof}
	If $G'=1$, there is nothing
	to prove, so suppose first that $G'$ is nontrivial and cyclic.
	Since $G$ is a finite $3$-group, it is nilpotent and
	$3$-abelian. Proposition \ref{balogh-juhasz} therefore gives
	\[
	\operatorname{dl}_L((FG)^-)
	=
	\left\lceil\log_2(|G'|+1)\right\rceil,
	\]
	and being $(FG)^-$ Lie metabelian implies that $|G'|\le 3$.
	
	Now suppose that $G'$ is noncyclic. We use induction
	on $|G'|$ and show that it suffices to consider the case
	where $G'\cong C_3\times C_3$.
	
	Since every nontrivial normal subgroup of a finite
	$3$-group intersects its center nontrivially, we can
	choose a subgroup $N$ such that
	$N\leq G'\cap Z(G)$ and $|N|=3$.
	
	The natural algebra homomorphism
	$\pi:FG\longrightarrow F(G/N)$ commutes with the
	classical involutions and maps $(FG)^-$ onto
	$(F(G/N))^-$. Indeed, if $z\in (F(G/N))^-$ and
	$\pi(w)=z$, then
	\[
	\pi\left(\frac{w-w^*}{2}\right)=z.
	\]
	Thus $(F(G/N))^-$ is also Lie metabelian.
	
	Since $|(G/N)'|=|G'/N|<|G'|$, the induction
	hypothesis yields
	\[
	|(G/N)'|=|G'/N|\leq 3.
	\]
	Consequently,
	\[
	|G'|=|N|\cdot |G'/N|\leq 9.
	\]
	As $G'$ is noncyclic, it follows that
	$G'\cong C_3\times C_3$ and $|G'/N|=3$.
	
	Moreover, $G'/N$ is a normal subgroup of order $3$
	in the finite $3$-group $G/N$, and hence it is
	central in $G/N$. Consequently,
	\[
	\gamma_3(G)\leq N\leq Z(G).
	\]
	Therefore, $\gamma_4(G)=1$, and since $G$ is
	nonabelian, its nilpotency class is either $2$ or $3$.
	
	Now, we will exclude both cases. We use the fact that for any
	subgroup $H\le G$, the vector spaces spanned by distinct
	cosets of $\Phi(H)=H^3H'$ form a direct sum in $FH$. Also,
	$(FH)^-\subseteq(FG)^-$, so $(FH)^-$ is Lie metabelian.

	Suppose first that $G$ has nilpotency class $2$. We claim that there
	exist $a,b,c\in G$ such that $u=(a,b)$, $v=(a,c)$ generate $G'$. Indeed, suppose that $(g,G)$ is cyclic for every $g\in G$.
	Choose independent commutators
	\[
	(x,y)=u,\qquad (z,t)=v.
	\]
	Then $(x,G)=(y,G)=\langle u \rangle$ and $(z,G)=(t,G)=\langle v\rangle$. 
	Every cross commutator between $\{x,y\}$ and $\{z,t\}$
	belongs to both $\langle u\rangle$ and $\langle v\rangle$,
	so is trivial. It follows that
	\[
	(xz,y)=u,\qquad (xz,t)=v,
	\]
	contradicting the cyclic property of $(xz,G)$. This proves our claim.
	
	Let $(b,c)=u^r v^s$. Replacing $b,c$ by
	$ba^{-s},ca^r$, respectively, preserves $u,v$ and gives $(b,c)=1$, so we can suppose that $b$ and $c$ are commute.
	
	Let $H=\langle a,b,c\rangle$. Then $H'=G'\cong C_3\times C_3$.
	A two-generated group of class $2$ has cyclic derived
	subgroup, so $H$ requires three generators. By the Burnside
	basis theorem, the images of $a,b,c$ form a basis of $H/\Phi(H)\cong C_3^3$.
	
	Consider
	\[
	T=[[a-a^{-1},b-b^{-1}],[a-a^{-1},c-c^{-1}]]=0.
	\]
	Its component supported on $a^2bc\,\Phi(H)$ comes only from
	choosing the positive group element in each of the four
	skew factors. Indeed, the possible total exponents of $a$
	are $2,0,-2$, which are distinct modulo $3$, while the
	exponents of $b,c$ are independently $1,-1$.
	This component is therefore $[[a,b],[a,c]]$.
	
	Using the centrality of $u,v$ and the relation $(b,c)=1$,
	we obtain
	\[
	[[a,b],[a,c]]
	=
	a^2bc\,u^{-2}v^{-2}(u-1)(v-1)(v-u).
	\]
	
	Keeping in mind that \(G'=\langle u,v\rangle \cong C_3\times C_3\) is central in $G$, we have $u^3=v^3=1$ and $uv=vu$. We can compute
	\[
		(u-1)(v-1)(v-u)=uv^2-u^2v+u^2-v^2+v-u\ne0.
	\]
	Since $a^2bc\,u^{-2}v^{-2}$ is a group element, the displayed
	component is nonzero, which contradicts $T=0$.
	
	Now suppose that $G$ has nilpotency class $3$. Then $\gamma_3(G)=N\leq Z(G)$, and $|\gamma_3(G)|=3$.
	Since $G'$ is not central, we can choose $a\in G$ that does not centralize $G'$ and here exists
	$b\in G$ such that $c=(a,b)\notin\gamma_3(G)$. Indeed, if $(a,b)\in\gamma_3(G)\leq Z(G)$ for every \(b\in G\), then the inner automorphism induced by \(a\) maps each element of \(G\) to itself multiplied by a central element, which contradicts the selection of $a$.
	
	Since $G'=\langle c,\gamma_3(G)\rangle$ and $a$ centralizes
	$\gamma_3(G)$, we must have $d=(c,a)\ne1$. Thus $G'=\langle c,d\rangle$, where $\gamma_3(G)=\langle d\rangle$. Put $(c,b)=d^t$. Replace $b$ by $b_1=ba^{-t}$ and put
	$c_1=(a,b_1)=cd^{-t}$.
	Then $(c_1,a)=d$, and $(c_1,b_1)=1$.
	Denoting $b_1,c_1$ as $b,c$, respectively, we have $G'=\langle c,d\rangle$, and
	\[
	c=(a,b),\quad d=(c,a),\quad
	c^3=d^3=1,\quad d\in Z(G),\quad(c,b)=1.
	\]
	
	Let $H=\langle a,b\rangle$. Since $H$ is nonabelian, the Burnside basis theorem states that $\{a\Phi(H), b\Phi(H)\}$ is a basis for $H/\Phi(H)$.
	Consider
	\[
	T=[[a-a^{-1},b-b^{-1}],[a-a^{-1},c-c^{-1}]]=0.
	\]
	Because $c\in H'\le\Phi(H)$, its component supported on
	$a^2b\,\Phi(H)$ is exactly
	\[
	[[a,b],[a,c-c^{-1}]].
	\]
	Indeed, the possibilities $2, 0, -2$ for the exponent of $a$, and $1, -1$ for the exponent of $b$, imply that the positive choices for both
	$a$ factors and for $b$, while both terms of $c-c^{-1}$ remain
	in the same coset.
	The relations above give 
	$[a,b]=ab(1-c^{-1})$, and $[a,c-c^{-1}]=ac(1-d)-ac^{-1}(1-d^{-1})$.

	Since $c^3=d^3=1$, we have
	\[
	[[a,b],[a,c-c^{-1}]] = a^2b\bigl(c^2-c^2d-c+cd^2+1-d\bigr).
	\]
	Since $c^2-c^2d-c+cd^2+1-d\ne 0$ and the factor $a^2b$ is invertible, it contradicts $T=0$.
	
	This completes the induction and proves
	$|G'|\le3$.
\end{proof}

This proposition is precisely the assertion of the first part of Theorem~2 in \cite{LEE2013}.

\begin{proposition}\label{pgreaterthen3}
	Let $F$ be a field of characteristic $p > 3$ and $G$ a torsion group, having no elements of order $2$. 
If $(FG)^{-}$ is Lie metabelian, then $G$ is abelian.
\end{proposition}

\begin{corollary}\label{finitePGroup}
	Let $G$ be a finite $p$-group and let \(\operatorname{char}F=p>2\).
	Then $(FG)^-$ is Lie metabelian if and only if $G$ is abelian, or $p=3$ and $G'\cong C_3$.
\end{corollary}
\begin{proof}
	The statement is a direct consequence of Lemma \ref{case_3} and Proposition \ref{pgreaterthen3}.
\end{proof}
We note that, in the previous corollary, the commutator subgroup is central.

\begin{corollary}\label{zerocharacteristic}
	Let $F$ be a field of characteristic $0$ and $G$ a group without $2$-elements. If $(FG)^{-}$ is Lie metabelian, then $G$ is abelian.
\end{corollary}

\begin{proof}
	If $(FG)^-$ is Lie metabelian, then it is Lie-solvable of derived length $2$.
	By Proposition \ref{solvability}, if \(G\) has no elements of order \(2\), Lie solvability of $(FG)^-$ implies that \(G\) is \(p\)-abelian, where \(p=\operatorname{char}F\). In characteristic zero, it means \(G'=1\).
\end{proof}

The following proposition is a consequence of Theorem $1$ in \cite{LEE2013} when the involution is classical. We note that the original theorem holds for any involution on \(FG\) obtained as the linear extension of an anti-automorphism of \(G\).

\begin{proposition}\label{Gnilpotent}
	Let $F$ be a field of characteristic different from $2$ and $G$ a finite group of odd order. If $(FG)^-$ is Lie metabelian, then $G$ is nilpotent.
\end{proposition}

\begin{proposition}[Lemma 8 in \cite{spinelli_1}]\label{solvability}
	Suppose that $p\ne 2$ and $G$ is a group without $2$-elements. If $(FG)^-$ is Lie solvable, then $G$ is $p$-abelian.
\end{proposition}

\begin{lemma}\label{centralElement}
	If an infinite group $G$ has finite commutator subgroup, then for every $g\in G$ there is a positive integer $m$, such that $g^{m}\in Z(G)$.
\end{lemma}
\begin{proof}
	Let $g\in G$ and consider the conjugation function $\varphi_g(x)=g^{-1}xg$ on $G$. Since \(G/G'\) is abelian, $g^{-1}x\,G'g=xG'$ for every $x\in G$.
	Therefore, \(\varphi_g\) is a permutation of the coset $xG'$. Suppose that $|G'|=s$. Therefore $\varphi_g^{\,s!}(x)=x$, that is $g^{-s!}xg^{s!}=x$, so, $m=s!$.
\end{proof}

\begin{proposition}[Levin, Rosenberger \cite{LevinBochum1986}]\label{levin}
	A noncommutative group algebra $FG$ of characteristic $p$ is Lie
	metabelian if and only if one of the following conditions holds: 
	\begin{enumerate}
		\item[1.] $p = 3$ and $G'$ is central of order $3$;
		\item[2.] $p = 2$ and $G'$ is central and elementary abelian of order dividing $4$.
	\end{enumerate}
\end{proposition}

\section{Proof of the main theorems}

In the first theorem multilinearity means that every monomial contains each variable exactly once, in particular, the statement can be applied to the polynomial (\ref{metabelequation}).

\begin{proof}[Proof of Theorem $1$]
	Choose an element \(z\in Z(G)\) of infinite order, and fix arbitrary elements \(a_1,\ldots,a_d\in FG\). For every positive integer \(N\), put $k_i(N)=z^Na_i-(z^Na_i)^*$.
	Since $z$ is central we have $k_i(N)=z^Na_i-z^{-N}a_i^*$.
	
	The element $k_i(N)$ is skew-symmetric, so our hypothesis gives
	\[
	f(k_1(N),\ldots,k_d(N))=0.
	\]
	By multilinearity of $f$, this substitution expands into \(2^d\) terms.
	For each subset \(I\subseteq\{1,\ldots,d\}\), define
	\[
	a_i^{(I)}=
	\begin{cases}
		a_i^*,&i\in I,\\
		a_i,&i\notin I.
	\end{cases}
	\]
	Centrality of \(z\) allows all powers of \(z\) to be collected outside each evaluation, giving
	\begin{equation}
		\begin{aligned}\label{multipolynomial}
			f(k_1(N),\ldots,k_d(N))&=\sum_{I\subseteq\{1,\ldots,d\}}
			(-1)^{|I|}z^{(d-2|I|)N}
			f(a_1^{(I)},\ldots,a_d^{(I)})\\
			&=\sum_{j=0}^{d}z^{(d-2j)N}B_j,
		\end{aligned}
	\end{equation}
	where
	\[
	B_j=(-1)^j
	\sum_{\substack{I\subseteq\{1,\ldots,d\}\\|I|=j}}
	f(a_1^{(I)},\ldots,a_d^{(I)}).
	\]
	In particular,
	\[
	B_0=f(a_1,\ldots,a_d),
	\qquad
	B_d=(-1)^d f(a_1^*,\ldots,a_d^*).
	\]
	Each \(B_j\) is independent of \(N\) and has finite support. Let $S_j$ denote the support of $B_j$, and let $r_j=d-2j$.
	We claim that, for all sufficiently large positive integers \(N\), the sets
	\[
	z^{r_0N}S_0,\ldots,z^{r_dN}S_d
	\]
	are pairwise disjoint.
	
	Indeed, fix distinct indices \(i,j\), and elements \(g\in S_i\), \(h\in S_j\). An intersection arising from this pair would require $z^{r_iN}g=z^{r_jN}h$,
	or equivalently, $z^{(r_i-r_j)N}=hg^{-1}$. This equation can hold for at most one integer \(N\). If it held for both \(N\) and \(M\), then
	\[
	z^{(r_i-r_j)(N-M)}=1.
	\]
	Because \(z\) has infinite order and $r_i-r_j=2(j-i)\ne0$, we would have \(N=M\).
	Therefore, there are only finitely many choices of \(i,j,g,h\). Hence only finitely many positive integers \(N\) can produce an intersection, proving the claim.
	
	Thus, for sufficiently large \(N\), these translated supports are pairwise disjoint.
	Equation (\ref{multipolynomial}), together with the linear independence of the group basis of \(FG\), then implies
	\[
	z^{(d-2j)N}B_j=0
	\qquad(0\le j\le d).
	\]
	
	For \(j=0\) we obtain $z^{dN}B_0=0$, where $z^{dN}$ is a unit, and it forces that $f(a_1,\ldots,a_d)=B_0=0$.
	Since \(a_1,\ldots,a_d\) were arbitrary, \(f\) vanishes on \(FG\). 
\end{proof}

\begin{proof}[Proof of Theorem $2$]

	First, suppose that the characteristic of $F$ is an odd prime.
	Evidently, if $FG\text{ is Lie metabelian}$, then $(FG)^-\text{ is Lie metabelian}$, so, it is sufficient to prove the other direction.
	
	Suppose first that $G$ is a torsion group. Thus $G$ is $p$-abelian by Proposition \ref{solvability}, so it is locally finite. Let \(H\le G\) be any finite subgroup. Then the order of $H$ is odd, and \((FH)^-\) is Lie metabelian. Proposition \ref{Gnilpotent} implies that \(H\) is nilpotent. Therefore
	\[
	H=P\times B,
	\]
	where \(P\) is a finite \(p\)-group and \(B\) is abelian of order coprime to \(p\).
	According to Corollary \ref{finitePGroup} we have  $H'=P'=1$, or $p=3$, and $H'\cong C_3$ is central in $H$.

	These conclusions true for every finite subgroup $H$, consequently,
	\[
	G'=1,
	\qquad\text{or}\qquad
	p=3,\,\, G'\cong C_3, \text{ and } G'\le Z(G).
	\]
	However, if $p=3$ and $G'=\langle c\rangle\le Z(G)$ has order $3$, then $(c-1)^3=0$ and
	\[
	[FG,FG]\subseteq(c-1)FG.
	\]
	Thus
	$[[FG,FG],[FG,FG]]
	\subseteq(c-1)^2[FG,FG]
	\subseteq(c-1)^3FG=0$ and $FG$ is Lie metabelian.
	
	Now suppose that $G$ contains an element of infinite order. Proposition \ref{solvability} states that, under the absence of elements of order $2$, Lie solvability of $(FG)^-$ implies that $G'$ is a finite $p$-group. According to Lemma \ref{centralElement} let us choose $g$ of infinite order and \(m>0\) such that $z=g^m \in Z(G)$. Thus $z$ is central and has infinite order.
	According to Theorem \ref{lievanish} $FG$ is Lie metabelian.

	Finally, the consequence of Proposition \ref{levin} and Corollary \ref{zerocharacteristic} completes the proof.
\end{proof}

\end{document}